\documentclass[11pt]{amsart}
    \pdfoutput=1
    \usepackage[T1]{fontenc}
\usepackage[maxbibnames=99]{biblatex}
    \usepackage{graphicx}
    \usepackage[english]{babel}
    \usepackage{framed}
    \usepackage[normalem]{ulem}
    \usepackage{amsmath}
    \usepackage{dynkin-diagrams}
    \usepackage{amsthm}
    \usepackage{amssymb}
    \usepackage{hyperref} 
    \usepackage[capitalize]{cleveref}
    \usepackage{comment}
    \usepackage{tikz}
    \usetikzlibrary{matrix,calc}
    \usepackage{mathtools}
    \usepackage{tikz-cd}
    \usepackage{amsfonts}
    \usepackage{enumerate}
    \usepackage[utf8]{inputenc}
    \usepackage[top=1 in,bottom=1in, left=1 in, right=1 in]{geometry}
       \usepackage{stmaryrd}

    \usepackage[colorinlistoftodos]{todonotes}
    \usepackage[all]{xy}
    \usepackage{mathrsfs}

    \newcommand{\Q}{\mathbb{Q}} 
    \newcommand{\Z}{\mathbb{Z}} 
    \renewcommand{\P}{\mathbb{P}} 
    
    \newcommand{\LT}{\mathfrak{t}}

    \newcommand{\Hom}{\operatorname{Hom}}
    
    \newcommand{\C}{\mathbb{C}} 
    \renewcommand{\O}{\mathcal{O}} 
    \newcommand{\F}{\mathcal{F}} 
    \newcommand{\D}{\mathcal{D}} 

    \theoremstyle{definition}
    \newtheorem{Theorem}{Theorem}[section]
    \newtheorem{Conjecture}[Theorem]{Conjecture}
    
    \newtheorem{Corollary}[Theorem]{Corollary}
    
    \newtheorem{Proposition}[Theorem]{Proposition}

    \newtheorem{Example}[Theorem]{Example}
    \newtheorem{Lemma}[Theorem]{Lemma}

    \title{The Campana-Peternell Conjecture Implies the D-Affine Conjecture}

    \newcommand{\LTd}{\LT^{\ast}}
\newcommand{\Spec}{\mathrm{Spec}}

\begin{document}

\newcommand{\Cox}{\mathrm{Cox}}
\newcommand{\affineClosureofBasicAffineSpace}{\overline{G/U}}
\newcommand{\affineClosureOfCotangentBundleofBasicAffineSpace}{\overline{T^*(G/U)}}
\newcommand{\SpecOfSymofSectionsOfTangentBundleOfBasicAffineSpace}{\text{Spec}(\text{Sym}_{\affineClosureofBasicAffineSpace}^{\bullet}(\mathcal{T}_{\overline{G/U}}))}
\newcommand{\ringOfFunctionsForBasicAffineSpace}{A}
\newcommand{\ringOfFunctionsForCOTANGENTBUNDLEOfBasicAffineSpace}{R}
\newcommand{\tangentSheafForBasicAffineSpace}{\mathcal{T}_{G/U}}
\newcommand{\symOfDirectSumOfRepsofFundamentalWeights}{\text{Sym}(\oplus_i E(\omega_i))}
\newcommand{\Sym}{\text{Sym}}
\newcommand{\projectionFromAffineClosureofCotangentBundleToAffineClosureofSpace}{\overline{\pi}}
\newcommand{\momentMapFromAFFINECLOSUREofCotangentSpaceWithGROUPG}{\overline{\mu}_G}
\newcommand{\momentMapFromAFFINECLOSUREofCotangentSpaceWithGROUPT}{\overline{\mu}_T}
\newcommand{\momentMapFromAFFINECLOSUREofCotangentSpacewithTOTALGROUP}{\overline{\mu}}
\newcommand{\singularLocusOfAffineClosureOfCOTANGENTBUNDLEofBasicAffineSpace}{Z}
\newcommand{\singularLocusOfAffineClosureofBasicAffineSpace}{Z_0}
\newcommand{\idealForSingularLocusOfAffineClosureOfCOTANGENTBUNDLEofBasicAffineSpace}{I_Z}
\newcommand{\groundfield}{k}
\newcommand{\LGd}{\mathfrak{g}^*}
\newcommand{\rhocheck}{\rho^{\vee}}
\newcommand{\unipotentRadicalOfPARABOLICSUBGROUP}{U_P}
\newcommand{\lieAlgebraOfUnipotentRadicalOfPARABOLICSUBGROUP}{\mathfrak{u}_P}
\newcommand{\affinizationOfGrothendieckSpringerResolution}{\LGd \times_{\LTd\sslash W} \LTd}
\newcommand{\smoothLocusOfAffineclosureBasicAffineSpace}{\mathcal{S}}
\newcommand{\Proj}{\mathrm{Proj}}
\newcommand\blfootnote[1]{%
  \begingroup
  \renewcommand\thefootnote{}\footnote{#1}%
  \addtocounter{footnote}{-1}%
  \endgroup
}
\newcommand{\dominantCharactersForT}{X^+(T)}
\newcommand{\Pic}{\mathrm{Pic}}
\newcommand{\Mov}{\mathrm{Mov}}
\newcommand{\tcN}{\widetilde{\mathcal{N}}}
\newcommand{\LUP}{\mathfrak{u}_P}
\newcommand{\LP}{\mathfrak{p}}
\newcommand{\Symt}{\mathrm{Sym}(\mathfrak{t})}
\renewcommand{\L}{\mathcal{L}}
\newcommand{\LU}{\mathfrak{u}}
\newcommand{\LL}{\mathfrak{l}}
\newcommand{\tg}{\widetilde{\mathfrak{g}}}
\newcommand{\tgP}{\tg_P}
\newcommand{\GtimesBp}{E}
\newcommand{\GtimesPp}{F}
\newcommand{\PROJECTIVIZATIONofGtimesBp}{\mathbb{P}(\GtimesBp)}
\newcommand{\PROJECTIVIZATIONofGtimesPp}{\mathbb{P}(\GtimesPp)}
\newcommand{\mapForPProjectiveBundle}{\pi_P}
\renewcommand{\S}{\mathcal{S}}
\newcommand{\mapForBProjectiveBundle}{\pi_B}
\newcommand{\quotientFromGModBtoGModP}{q}
\newcommand{\OOneForProjectivizationofGtimesBp}{A_B}
\newcommand{\OOneForProjectivizationofGtimesPp}{A_P}
\author{Tom Gannon} 
\address{University of California, Riverside: 900 University Ave. Riverside, CA, USA.}
\email{tom.gannon@ucr.edu}
\urladdr{https://profiles.ucr.edu/app/home/profile/tomg}

\author{Feliks R\k{a}czka}
\address{Department of Mathematics, University of Michigan, 2074 East Hall, 530 Church Street, Ann Arbor, MI 48109-1043, USA.}
\email{fraczka@umich.edu}
\urladdr{https://lsa.umich.edu/math/people/postdoc-faculty/feliks-raczka.html}

\begin{abstract}
The $\D$-affine conjecture states that if $X$ is a smooth projective complex variety for which the global sections functor on the abelian category of $\D$-modules on $X$ is exact and conservative, then $X$ is isomorphic to $G/P$ for some semisimple algebraic group $G$ and some parabolic subgroup $P$. We prove that if this global sections functor is exact (but not assumed to be conservative) then the tangent bundle on $X$ is nef and $X$ is Fano; in other words, we prove that $X$ satisfies the hypotheses of the \textit{Campana-Peternell conjecture}. In particular, assuming the results of a recent preprint of Jiang-Li on the proof of the Campana-Peternell conjecture, our results yield a proof of the $\D$-affine conjecture. 

We also give a counterexample to the positive characteristic analogue of the $\D$-affine conjecture.
\end{abstract}
\maketitle
\section{Introduction} For a smooth projective complex variety $X$, we will say that $X$ is 
$\D$\textit{-affine} if the global sections functor
\begin{equation}\label{Global Sections on DMod}\Gamma: \D_X\mathrm{-mod} \to \mathrm{Vect}\end{equation} on the abelian category of $\D_X$-modules is exact and conservative. We will also say that $X$ is $\D$\textit{-exact} if \eqref{Global Sections on DMod} is exact. Celebrated theorems of Beilinson-Bernstein \cite{BeilinsonBernsteinLocalisation} \cite[Theorem~3.3.1]{BeilinsonBernsteinProofofJantzenConjectures}, \cite{BeilinsonBernsteinProofofJantzenConjectures} give that if $X$ is a \textit{partial flag variety} (in other words, a quotient $G/P$ of a semisimple algebraic group that is projective as a $\C$-scheme) then $X$ is $\D$-affine \cite[Theorem~3.7]{HollandPoloFlag}. The $\D$\textit{-affine conjecture} \cite{RumyninDAffinity}, \cite{LangerDAffine} states that these are the only such smooth, projective $\D$-affine varieties:

\begin{Conjecture}(The $\D-$affine conjecture)\label{D-affine Conjecture}
If $X$ is a smooth projective complex variety which is $\D$-affine, then $X$ is a partial flag variety.
\end{Conjecture}

The main result of this paper is to reduce Conjecture \ref{D-affine Conjecture} to another conjecture in algebraic geometry known as the $\textit{Campana-Peternell conjecture}$ \cite[\textsection~11.2]{CampanaPeternellNefTangent} \cite{CampanaPeternellSurvey}. To state this conjecture precisely, we first recall that a line bundle $\L$ on a projective scheme $Z$ is \textit{nef} if for any smooth projective irreducible curve $C \to Z$, the pullback of $\L$ to $C$ has nonnegative degree, and we say that a smooth projective scheme $Z$ is \textit{Fano} if the dual of the canonical sheaf is ample. More generally, we say a vector bundle $E$ is nef if $\mathcal{O}(1)$ is nef on the projectivisation of $E$. With this notation, we may state the Campana-Peternell conjecture:

\begin{Conjecture} \label{Campana Peternell Conjecture}\cite[Conjecture~1.2]{CampanaPeternellSurvey}
If $X$ is Fano and has nef tangent bundle, then $X$ is a partial flag variety.
\end{Conjecture}

The main result of this paper is to reduce Conjecture \ref{D-affine Conjecture} to Conjecture \ref{Campana Peternell Conjecture}. Specifically, we prove:

 \begin{Theorem}\label{Campana-Peternell Implies D-Affine}
If $X$ is a smooth projective $\D$-exact complex variety, then $X$ is Fano and has nef tangent bundle.
\end{Theorem}

In particular, since the Campana-Peternell conjecture for smooth projective varieties has been proved for dimensions of at most five by \cite{CampanaPeternellNefTangent,CampanaPeternellFourfolds,MokNefTangent,HwangRigidity,WatanabeFivefolds,KanemitsuFivefolds}, Theorem \ref{Campana-Peternell Implies D-Affine} implies the $\D$-affine conjecture also holds for varieties of dimension at most five. Moreover, assuming the results of a recent preprint \cite[Theorem~1.1]{OpenAICampanaPeternellSix}, we obtain $\D$-affine conjecture in dimension 6. While this paper was being written, a preprint of Jiang and Li \cite[Theorem~70.1]{JiangLiNefTangent} also appeared, which proposes a proof in all dimensions. We summarize these results:

\begin{Corollary}
Assume $X$ is $\D$-exact of dimension $d$. If $d \leq 5$, then $X$ is a partial flag variety. The same claim holds if $d = 6$ or for arbitrary $d$ assuming the results of the preprints \cite[Theorem~1.1]{OpenAICampanaPeternellSix} or \cite[Theorem~70.1]{JiangLiNefTangent} respectively.
\end{Corollary}

Let us mention that the $\D$-affine conjecture has been proved unconditionally, without reduction to the Campana-Peternell conjecture, for curves and surfaces by Langer \cite{LangerDAffine}, see also \cite{RumyninDAffinity}. Thomsen \cite{THOMSEN_1997} also proved in 1997 that the conjecture holds for toric varieties, and Van den Bergh \cite{10.1007/BFb0083507} showed that weighted projective spaces are (singular) $D$-affine varieties.

We also show that the characteristic $p$ analogue of the $\D$-affine conjecture is false in general, see Section \ref{Char p D affine}.
\subsection*{Acknowledgments} We thank Burt Totaro for introducing us to the Campana-Peternell conjecture and suggesting a connection of it to the $\D$-affine conjecture. We would also like to thank Adrian Langer for originally posing this question to us in a talk given at the 2019 conference \textit{Representation Theory and D-modules} in Rennes, France. We also thank Rok Gregoric, Joaqu\'in Moraga, and Kendric Schefers for many interesting and useful discussions. 

Apart from some bibliographical changes and typo corrections, all text in this paper was human generated. The key ideas in this paper, however, were generated by artificial intelligence: in particular, we wrote this document to understand the output \cite{hexagon:2612.08601v1} provided by ChatGPT Astra 6.2 to a prompt written by the author. The authors assume full responsibility for the contents of this document. 


\section{Proof of Theorem \ref{Campana-Peternell Implies D-Affine}}

\subsection{Global Generation of Characteristic Zero Differential Operators}\label{Global Generation of Characteristic Zero Differential Operators Subsection}Recall that, given a quasicoherent sheaf $\F$ on $X$ and global sections $s_1, ..., s_r$, we can define the sheaf $\sum_{i=1}^{r}\mathcal{O}_{X}s_{i}$ as the image of the map $\O_X^{\oplus r} \to \F$ sending an $r$-tuple $(f_1, ..., f_r)$ to $\sum_{i = 1}^r f_is_i$. We will apply this for the quasicoherent sheaf $\D$ of differential operators on $X$:

\begin{Proposition}\label{Global Generation of leq one}
If $X$ is $\D$-exact, there exists a finite collection of global differential operators $\Phi_{ij}$ on $X$ such that $\D^{\leq 1}$ is a subsheaf of $\sum_{i, j}\Phi_{ij}\O_X$.
\end{Proposition}

\begin{proof}
Since $X$ is projective, there exists an ample line bundle $\L_0$ on $X$. By the global-generation criterion for ampleness \cite[Theorem~16.2.2(b)]{VakilRisingSeaFoundationsofAlgebraicGeometry}, we may choose $n$ sufficiently large that both $\L := \L_0^n$ and $\D^{\leq 1} \otimes \L$ are globally generated, viewing $\D^{\leq 1}$ as a \textit{right} $\O_X$-module.\footnote{Observe that the sheaf $\D^{\leq 1}$ of differential operators of order at most one is a coherent sheaf on $X$ because it is an extension of the tangent sheaf and $\O_X$, both of which are coherent.} By global generation, there are surjective maps \begin{equation}\label{First Surjection}\O_X^{\oplus \ell} \twoheadrightarrow{} \L\text{, } (f_1, ..., f_\ell) \mapsto \sum_i f_is_i\end{equation} and \begin{equation}\label{Second Surjection}\O_X^{\oplus r} \twoheadrightarrow{} \D^{\leq 1} \otimes \L\text{, } (f_1, ..., f_r) \mapsto \sum_i t_i f_i\end{equation} for some $s_i \in \Gamma(X, \L)$ and some $t_j \in \Gamma(X, \D^{\leq 1} \otimes \L)$. We obtain a similar surjection \begin{equation}\label{Similar surjection}\D^{\oplus \ell} \twoheadrightarrow{} \D \otimes \L\text{, } (\Phi_1, ..., \Phi_\ell) \mapsto \sum_i \Phi_i \otimes s_i\end{equation} by tensoring the map \labelcref{First Surjection} with $\D$, viewed as a right $\O_X$-module. Since \labelcref{Similar surjection} is surjective and the global sections functor is exact on $\D$-modules, the map \labelcref{Similar surjection} is surjective after taking global sections. Therefore, for every $j$ there exists some $\Phi_{ij}$ such that $t_j = \sum_i\Phi_{ij} \otimes s_i$. Therefore, setting $\S := \sum_{i, j}\Phi_{ij}\O_X$, we see that, by construction, the natural inclusion \[\D^{\leq 1} \otimes \L \subseteq \D \otimes \L\] factors through the subsheaf $\S \otimes \L$. 
Since tensoring with any line bundle is an equivalence of categories, we deduce that $\D^{\leq 1}$ factors through $\S$, as desired.
\end{proof}

\begin{Corollary}\label{Global Generation of D Modules in Characteristic Zero}
    The differential operators on any $\D$-exact variety $X$ are globally generated as a right $\O_X$-module.
\end{Corollary}


\begin{proof}
    Let $\mathcal{S} := \sum_{\Phi \in \D(X)}\Phi\O_X \subseteq \D$. Observe that $\mathcal{S}$ is stable under left multiplication by any element of $\D(X)$. We also claim that $\mathcal{S}$ is a right ideal of $\D$ as well: indeed, it is enough to show that $\mathcal{S}$ is closed under right multiplication by vector fields (since it is obviously closed under right multiplication by functions) and for any global differential operator $\Phi$, any local function $f$, and any local vector field $v$, we have \[(\Phi f )v = \Phi(fv) = \sum_{ij}\Phi(\Phi_{ij}f_{ij}) = \sum_{ij}(\Phi\Phi_{ij})f_{ij} \in \mathcal{S}\] by Proposition \ref{Global Generation of leq one}. Since $1 \in \mathcal{S}$, we conclude that $\mathcal{S} = \D$. 
\end{proof}

\subsection{Spreading Out Differential Operators}
Our proof will proceed by proving an analogue of Corollary \ref{Global Generation of D Modules in Characteristic Zero} after \lq reducing $X$ modulo $p$.\rq{} In this section, we make this claim more precise. 

\medskip
\noindent

\subsubsection{Passage to characteristic $p$ in general} We temporarily let $X$ denote any smooth finite type $\C$-scheme.  
\begin{Proposition}\label{Spreading Out}
    There exists a finitely generated $\Z$-subalgebra $R_0 \subseteq \C$, a scheme $\tilde{X}$ smooth over $\Spec(R_0)$ along with a canonical isomorphism \[X \cong \Spec(\C) \times_{\Spec(R_0)} \tilde{X}\] of $X$ with the specialization of $\tilde{X}$ to $\Spec(\C)$.
\end{Proposition}

Before proving Proposition \ref{Spreading Out}, we give the following example which illustrates the idea of the proof of this proposition in the affine case; the general case involves repeatedly applying the examples of the above case and making $R$ larger to respect the gluing maps:

\begin{Example}
If $X$ is the affine scheme $\Spec(\C[x, y]/(\frac{1}{3}x^2 - 2y))$, then we can define a $\tilde{X}_0 := \Spec(\Z[\frac{1}{3}][x, y]/(\frac{1}{3}x^2 - 2y))$ over the ring $R_0 := \Z[\frac{1}{3}]$. Observe that there is a natural isomorphism \[X \cong \tilde{X}_0 \times_{\Spec(R_0)} \Spec(\C)\] induced by the inclusion $R_0 \subseteq \C$. We have that $\Omega^1_{\tilde{X}_0/R_0}$ is generated as an $\O_{\tilde{X}_0}$-module by $dx$ and $dy$ subject to the relation that $\frac{2}{3}xdx - 2dy = 0$. If we set $R := R_0[\frac{1}{2}] = \Z[\frac{1}{6}]$ and $\tilde{X} := \Spec(R[x, y]/(\frac{1}{3}x^2 - 2y)$, then  $\Omega^1_{\tilde{X}/R} \cong R \otimes_{R_0 }\Omega^1_{\tilde{X}_0/R_0}$ is a free $\O_{\tilde{X}}$-module of rank one, and therefore $X$ is smooth over $\Spec(R)$.
\end{Example}
\begin{proof}[Proof of Proposition \ref{Spreading Out}]
The existence of a finitely generated $\Z$-subalgebra $R_0$ and an $R$-scheme $\tilde{X}_0$ equipped with a not necessarily smooth morphism follows immediately from \cite[Lemma 32.10.1]{StacksProject}. Since smoothness of a morphism is open, the fact that $X$ itself is smooth implies that there exists some localization $R := R_0[\frac{1}{r}]$ such that \[\tilde{X} := \tilde{X}_0 \times_{\Spec(R_0)} \Spec(R) \to \Spec(R)\] is smooth, which establishes our claim.
\end{proof}

We will use the scheme of $\tilde{X}$ to construct an analogue of differential operators for the $R$-scheme $\tilde{X}$. 

For a scheme $X$ over $\Spec(R)$, we let $\D^R_X$ denote the universal enveloping algebroid of the tangent Lie algebroid $\mathcal{T}_{X/R} := \mathscr{H}\!om_{\O_X}(\Omega^1_{X/R}, \O_X)$ of $R$-linear derivations on $X$. Concretely, to any affine open $\Spec(A)$ of $X$, this sheaf assigns the quotient of the tensor $R$-algebra generated by $A$ and $\mathcal{T}_{X/R}(\Spec(A)) = \Hom_A(\Omega^1_{A/R}, A)$ by the relations that $1_A = 1$, $a \otimes b = ab$, $a \otimes \nu = a\nu$, $\nu a - a\nu = \nu(a)$ and $\nu\eta - \eta\nu = [\nu, \eta]$ where $\nu, \eta \in \mathcal{T}_{X/R}(\Spec(A))$ and $a,b \in A$. (If $R$ is a field of characteristic zero and $X$ is smooth over $\Spec(R)$, this recovers the ordinary differential operators on $X$, and if $R$ is a field of characteristic $p$ then $\D^R_X$ is known as the \textit{sheaf of crystalline differential operators}.) Although this sheaf is defined for any scheme $X$ over $\Spec(R)$, when $X$ is smooth as an $R$-scheme it enjoys the following specialization property:

\begin{Proposition}\label{Specialization of Universal Enveloping Algebra of Tangent Lie Algebroid}
If $X \to \Spec(R)$ is smooth and $\Spec(R') \to \Spec(R)$ is a map of affine schemes, then there is a canonical isomorphism \[R' \otimes_R \D_X^R \xrightarrow{\sim} u_*\D_{X_{R'}}^{R'}\] of quasicoherent sheaves of algebras on $X$, where $X_{R'} := \Spec(R') \times_{\Spec(R)} X$ and $u:X_{R'}\to X$ is the projection. This isomorphism is compatible with the obvious filtrations.
\end{Proposition}

\begin{proof}
The natural map \[u^*\Omega^1_{X/R} \xrightarrow{\sim} \Omega^1_{X_{R'}/R'}\] is an isomorphism by \cite[Exercise 21.2.K]{VakilRisingSeaFoundationsofAlgebraicGeometry}. Since $X \to \Spec(R)$ is smooth, $\Omega^1_{X/R}$ is finite locally free, so its dual commutes with pullback. Thus
\begin{equation}
\mathcal{T}_{X_{R'}/R'}
= \mathscr{H}\!om_{\O_{X_{R'}}}(\Omega^1_{X_{R'}/R'},\O_{X_{R'}})
\cong u^*\mathscr{H}\!om_{\O_X}(\Omega^1_{X/R},\O_X)
= u^*\mathcal{T}_{X/R}.
\end{equation}

We can construct this map on any affine open cover and sheafify, and we may therefore assume that $X$ is affine and that $\Omega^1_{X/R}$ and thus $\mathcal{T}_{X/R}$ are trivial. Choose a trfivialization of $\mathcal{T}_{X/R}$. Via the above isomorphism, we obtain a trivialization of $\mathcal{T}_{X_{R'}/R'}$. Therefore both rings $R' \otimes_R \D_X^R$ and $\D_{X_{R'}}^{R'}$ are generated, as $R'$-algebras, by $R'$ and the same generating set subject to the same relations. From this, we obtain our desired isomorphism.
\end{proof}


\subsubsection{Global Generation of Characteristic $p$ Differential Operators}We now continue the notation of Section \ref{Global Generation of Characteristic Zero Differential Operators Subsection}. We choose an $R_0$ and a scheme $\tilde{X}_0$ as in Proposition \ref{Spreading Out}. We also fix a positive integer $m$ such that $\Phi_{ij} \in \Gamma(\D^{\leq m}_X)$ for every $i, j$. The following Lemma informally states that we can \lq spread out\rq{} the containment of Proposition \ref{Global Generation of leq one} to obtain an analogous containment for differential operators on a smooth scheme $\tilde{X}$ defined over some finite type $\Z$-subalgebra of $\C$:


\begin{Lemma}\label{Spreading Out Everything (almost) Everywhere All at Once}
    There exists some finitely generated $\Z$-subalgebra $R \subseteq \C$ containing $R_0$ such that if $\tilde{X} := \tilde{X}_0 \times_{\Spec(R_0)} \Spec(R)$ then  \begin{enumerate}
        \item The scheme $\tilde{X}$ is smooth, and, setting $\tilde{\D} := \D_{\tilde{X}}^{R}$, there are global sections $\tilde{\Phi}_{ij}$ of $\tilde{D}^{\leq m}$ such that, upon specialization under the isomorphism of Proposition \ref{Specialization of Universal Enveloping Algebra of Tangent Lie Algebroid}, $\tilde{\Phi}_{ij}$ identifies with $\Phi_{ij}$ for all $i, j$.
        \item The inclusion $\tilde{\D}^{\leq 1} \subseteq \tilde{\D}^{\leq m}$ of right $\O_{\tilde{X}}$-modules naturally factors through the subsheaf $\sum_{ij}\tilde{\Phi}_{ij}\O_{\tilde{X}}$.
    \end{enumerate}
\end{Lemma}

\begin{proof}
Choose an $R_0$ and a scheme $\tilde{X}_0$ over $\Spec(R_0)$ as in Proposition \ref{Spreading Out}. Choose an affine open cover consisting of affine open sets $\tilde{U}_\alpha$ of $\tilde{X}_0$ on which $\Omega^1_{\tilde{U}_\alpha/R_0}$, and thus $\mathcal{T}_{\tilde{U}_\alpha/R_0}$, are trivial. Choose such an affine open $\tilde{U}_0$ in this cover, and write $\tilde{U}_0 \cong \Spec(\tilde{A}_0)$ where $\tilde{A}_0 := R_0[x_1, ..., x_n]/(p_1, ..., p_c)$.  Taking the preimage along the specialization map and using the isomorphism of Proposition \ref{Specialization of Universal Enveloping Algebra of Tangent Lie Algebroid}, we obtain an open cover of affine open subsets $U \cong \Spec(A)$, where $A := \C \otimes_{R_0} \tilde{A}_0 \cong \C[x_1, ..., x_n]/(p_1, ..., p_c)$, on which a trivialization of $\mathcal{T}_{\tilde{U}_0/R_0}$ induces a trivialization of $\mathcal{T}_{U/\C}$. We first prove the analogue of Lemma \ref{Spreading Out Everything (almost) Everywhere All at Once} where $X$ is replaced with $U$, $\tilde{X}_0$ is replaced with $\tilde{U}_0$, and the $\Phi_{ij}$ are replaced with their restrictions to $U$. 

On this open subset, we can trivialize $\mathcal{T}_{\tilde{U}_0/R_0}$, say via an isomorphism $\O_{\tilde{U}_0}^{\oplus d} \xrightarrow{\sim} \mathcal{T}_{\tilde{U}_0/R_0}$ sending the $r$th standard basis vector to $\tilde{t}_r$. Set $\tilde{t}_0 := 1$. We can also choose generators $\tilde{g}_1, ..., \tilde{g}_q$ of the right $\tilde{A}_0$-module $M_0 := \Gamma(\tilde{U}_0, (\D_{\tilde{U}_0}^{R_0})^{\leq m})$. The specializations $t_0, ..., t_d$ and $g_1, ..., g_q$ give a basis, respectively a generating set, of $\D^{\leq 1}(U)$, respectively $\D^{\leq m}(U)$, as right $A$-modules. 

We now lift the $\Phi_{ij}$. To this end, we observe that, for every $i, j$, there exist $a_{ijk} \in A$ such that $\Phi_{ij} = \sum_{k}g_ka_{ijk}$. Under the isomorphism $\tilde{A}_0 \cong R_0[x_1, ..., x_n]/(p_1, ..., p_c)$ we may enlarge $R_0$ if necessary to obtain a finitely generated $\Z$-subalgebra $R_1$ of $\C$ such that each $a_{ijk}$ has a lift $\tilde{a}_{ijk} \in R_1 \otimes_{R_0} \tilde{A}_0$. Using this, we may define \[\tilde{\Phi}_{ij} := \sum_{k}\tilde{g}_k\tilde{a}_{ijk}\] in the module $R_1 \otimes_{R_0} M_0$. 

Similarly, by the containment of Proposition \ref{Global Generation of leq one}, for each $0 \leq r \leq d$ there exist $b_{ijr} \in A$ such that \begin{equation}\label{Tangent Vector Equation in Characteristic Zero}t_r = \sum_{i, j}\Phi_{ij}b_{ijr}.\end{equation} Taking a larger (finitely generated) $\Z$-subalgebra $R_2 \supseteq R_1$ if necessary, we may assume that each $b_{ijr}$ has a lift $\tilde{b}_{ijr} \in R_2 \otimes_{R_0} \tilde{A}_0$. Finally, since the kernel of the specialization map \[R_2 \otimes_{R_0} M_0 \to \D^{\leq m}(U)\] is $R_2$-torsion, we may localize $R_2$ if necessary so that this map is injective. Therefore \labelcref{Tangent Vector Equation in Characteristic Zero} gives the analogue \begin{equation}\label{Tangent Vector Equation over the Base Ring}\tilde{t}_r = \sum_{i, j}\tilde{\Phi}_{ij}\tilde{b}_{ijr}\end{equation} since this equation holds after localization. This gives the desired claim. Finally, we apply a similar procedure to a finite subcover of this open cover, taking a common $R \supseteq R_2$. Finally, we lift the gluing maps in an analogous manner, which shows our claim. 
\end{proof}
Now choose some finitely generated $\Z$-subalgebra $R$ and some $\tilde{X}$ as in Lemma \ref{Spreading Out Everything (almost) Everywhere All at Once}. Since $R$ is finitely generated as a $\Z$-algebra, it has an $\mathbb{F}_q$-point for some power $q$ of some prime $p$.\footnote{Indeed, we claim that any closed point of $\Spec(R)$ is an $\mathbb{F}_q$-point for some prime power. To see this, first observe that $\Spec(R)$ is a closed subscheme of $\Z[x_1, ..., x_r]$ by finite generation. Therefore it suffices to show that any closed point of $\Z[x_1, ..., x_r]$ is an $\mathbb{F}_q$ point for some prime power $q$. To see this, let $\frak{m}$ denote the maximal ideal corresponding to this closed point, and let $K$ denote the field $\Z[t_1, ..., t_n]/\frak{m}$. If $p \in \mathfrak{m}$ then $\mathfrak{m}$ also corresponds to a maximal ideal in $\mathbb{F}_p[t_1, ..., t_n]$. Therefore, by Hilbert's Nullsellensatz in the form of \cite[Theorem 3.2.6]{VakilRisingSeaFoundationsofAlgebraicGeometry}, $K$ is a finite field extension of $\mathbb{F}_p$ and thus corresponds to an $\mathbb{F}_q$-point for some power $q$ of $p$.

On the other hand, if $K$ has characteristic $0$, then $\mathfrak{m}$ corresponds to an ideal of $\Q[x_1, ..., x_n]$. Therefore, again by Hilbert's Nullsellensatz, $K$ is finitely generated as a $\Q$-vector space. Therefore there exists an integer $d$ such that every element in the image of $x_1. ,,,. x_n$ in $K$ is integral over $\Z[\frac{1}{d}$, and so $K$ is integral over the subring $\Z[\frac{1}{d}]$. However, any field which is integral over a subring must itself be a field, which is a contradiction.} We fix some prime power $q = p^e$ once and for all and let $\overline{X} := \tilde{X} \times_{\Spec(R)} \Spec(\mathbb{F}_q)$ denote the base change to this $\mathbb{F}_q$-point. We also let $\overline{\D}$ denote the ring of differential operators on $\overline{X}$, with similar notations for the schemes $\overline{\D}^{\leq j}$ for any integer $j$ and $\overline{\Phi}_{ij}$ for the image of $\tilde{\Phi}_{ij}$ under the isomorphism of Proposition \ref{Specialization of Universal Enveloping Algebra of Tangent Lie Algebroid}. 

Specializing the containment of Lemma \ref{Spreading Out Everything (almost) Everywhere All at Once}(2) to this $\mathbb{F}_q$-point, we obtain the containment $\overline{\D}^{\leq 1} \subseteq \sum_{ij}\overline{\Phi}_{ij}\O_{\overline{X}}$. From this, we obtain the following Corollary, whose proof is completely parallel to that of Corollary \ref{Global Generation of D Modules in Characteristic Zero}: 

\begin{Corollary}\label{Crystaline DiffOps Globally Generated}
The crystaline differential operators on $\overline{X}$ are globally generated.
\end{Corollary}

\subsection{Nefness in characteristic $p$}

\begin{Proposition}
The tangent bundle on $\overline{X}$ is nef. 
\end{Proposition}

\begin{proof}
The crystaline differential operators on $\overline{X}$ are globally generated by Corollary \ref{Crystaline DiffOps Globally Generated}. Thus, for some possibly infinite index set $I$, there is a surjection of right $\O_{\overline{X}}$-modules \begin{equation}\label{Global Surjection for Crystaline Differential Operators}\O_{\overline{X}}^{(I)} \twoheadrightarrow \D_{\overline{X}},\end{equation} where the superscript $(I)$ denotes a direct sum indexed by $I$. Let $F: \overline{X} \to \overline{X}^{(1)}$ denote the relative Frobenius. Since the Frobenius map is the identity as a map of topological spaces, $F$ is in particular affine. Therefore, since $F$ also commutes with direct sums, we obtain a surjection \begin{equation}
F_*(\O_{\overline{X}})^{(I)} \to F_*(\D_{\overline{X}})
\end{equation} of $\O_{\overline{X}}$-modules. 

Now, we recall a central result \cite[Theorem 2.2.3]{BMRLocalization} of Bezrukavnikov-Mirkovi\'c-Rumynin, which states that $\D_{\overline{X}}$ is an \textit{Azumaya algebra} (a sheaf of algebras \'etale locally isomorphic to a matrix algebra) over the Frobenius twist cotangent bundle $T^*(\overline{X})^{(1)}$ of the Frobenius twist of $\overline{X}$. Automorphisms of an Azumaya algebra over its center are locally inner. Indeed, on overlaps of \'etale trivializations the transition automorphisms of the matrix algebra are locally given by conjugation by an invertible matrix \cite[Lemma~59.62.1]{StacksProject}. Since matrix trace is invariant under conjugation, the local traces glue to give the reduced trace map \begin{equation}
    \label{Trace Map} \D_{\overline{X}} \to \O_{T^*(\overline{X})^{(1)}} = \Sym_{\overline{X}^{(1)}}(T_{\overline{X}^{(1)}})
\end{equation} of sheaves on $\overline{X}^{(1)}$. We can equivalently view this as a surjection \begin{equation}\label{Trace Map} F_*(\D_{\overline{X}}) \to \O_{T^*(\overline{X})^{(1)}} = \Sym_{\overline{X}^{(1)}}(T_{\overline{X}^{(1)}})
\end{equation} of sheaves on $\overline{X}$. Combining this surjection with \labelcref{Global Surjection for Crystaline Differential Operators}, we obtain a surjection \begin{equation}\label{Key Surjection}
    F_*(\O_{\overline{X}})^{(I)} \twoheadrightarrow{} \Sym_{\overline{X}^{(1)}}(T_{\overline{X}^{(1)}})
\end{equation} of quasicoherent sheaves on $\overline{X}$. 

We now claim that the tangent bundle on $\overline{X}^{(1)}$ is nef; since $\overline{X}^{(1)} \cong \overline{X}$ as schemes, this obviously implies that $\overline{X}$ has a nef tangent bundle as well. By the Barton-Kleiman criterion \cite[Proposition~6.1.18(i)]{LazarsfeldPositivityInAlgebraicGeometryVOLUMETWO}, it suffices to prove that, for any smooth irreducible projective curve $C$, any finite map $\nu: C \to \overline{X}^{(1)}$, and any surjection $\nu^*(\mathcal{T}_{\overline{X}^{(1)}}) \twoheadrightarrow{} \mathcal{L}$ onto a line bundle $\mathcal{L}$, we have that the degree of $\mathcal{L}$ is nonnegative. Fix such a $C$, $\nu$, and $\mathcal{L}$. There exists a line bundle $\mathcal{L}'$ such that $F_*(\O_{\overline{X}}) \otimes \mathcal{L}'$ is globally generated. Tensoring this line bundle with the map \labelcref{Key Surjection}, we see that there exists a line bundle $\mathcal{L}'$ such that $\Sym_{\overline{X}^{(1)}}(T_{\overline{X}^{(1)}}) \otimes \mathcal{L}'$ is globally generated; in particular, there exists a line bundle $\mathcal{L}'$ such that $\Sym^m_{\overline{X}^{(1)}}(T_{\overline{X}^{(1)}}) \otimes \mathcal{L}'$ is globally generated for all nonnegative integers $m$. Since the pullback of a globally generated bundle is globally generated, we obtain that \[\nu^*(\Sym^m_{\overline{X}^{(1)}}(T_{\overline{X}^{(1)}}) \otimes \mathcal{L}') \cong \nu^*(\Sym^m_{\overline{X}^{(1)}}(T_{\overline{X}^{(1)}})) \otimes \nu^*(\mathcal{L}') = \Sym^m(\nu^*(\mathcal{T}_{\overline{X}^{(1)}})) \otimes \nu^*(\mathcal{L}')\] is globally generated for any nonnegative integer $m$. Since we have a surjective map \[\Sym^m(\nu^*(\mathcal{T}_{\overline{X}^{(1)}}))\twoheadrightarrow{} \Sym^m(\mathcal{L})  = \mathcal{L}^{\otimes m}\] we see that  $\mathcal{L}^{\otimes m} \otimes \nu^*(\mathcal{L}')$ is globally generated for all nonnegative integers $m$ as well. We deduce that \[0 \leq \mathrm{deg}(\mathcal{L}^{\otimes m} \otimes \nu^*(\mathcal{L'})) = m\cdot \mathrm{deg}(\mathcal{L}) + \mathrm{deg}(\nu^*(\mathcal{L'}))\] for all nonnegative integers $m$, and so $\mathrm{deg}(\mathcal{L}) \geq 0$, as desired.
\end{proof}

\begin{Corollary}\label{Nef Tangent Bundle}
    The tangent bundle on $X$ is nef. 
\end{Corollary}

\begin{proof}
Assume for the sake of contradiction that $\mathcal{T}_X$ is not nef. Then, the Barton-Kleiman criterion \cite[Proposition~6.1.18(i)]{LazarsfeldPositivityInAlgebraicGeometryVOLUMETWO} for nefness, there exists some smooth projective irreducible curve $C$, a finite map $\nu: C \to X$, and a quotient \begin{equation}\label{Quotient Map}\nu^*(\mathcal{T}_X) \twoheadrightarrow{ \mathcal{L}}\end{equation} for which the degree of $\L$ is negative. Spreading out, there exists a finitely generated $\Z$-subalgebra $R$, $R$-schemes $\tilde{C}$ and $\tilde{X}$ which recover $C$ and $X$ after specialization along the complex point given by the inclusion $R \subseteq \C$,  and a map $\tilde{\nu}: \tilde{C} \to \tilde{X}$ which specializes to $\nu$ in the natural way. We may enlarge $R$ if necessary and assume our quotient map \labelcref{Quotient Map} lifts to a map \begin{equation}\label{Spreaded Out Quotient Map}
    \tilde{\nu}^*(\mathcal{T}_{\tilde{X}}) \xrightarrow{} \tilde{\L}
\end{equation} and, extending $R$ further if necessary, we may assume the cokernel of this map is zero and therefore the map \labelcref{Spreaded Out Quotient Map} is surjective. Finally, localizing $R$ if necessary, we may assume that $\tilde{C} \to \Spec(R)$ is proper and smooth of relative dimension one by \cite[Lemma~32.13.1]{StacksProject} and generic smoothness respectively; in particular, this morphism is flat. 

The Euler characteristics of $\tilde{\L}$ and $\O_{\tilde{C}}$ on the fibers of this proper flat family are locally constant. Since $\Spec(R)$ is connected, the degree
\[\deg(\L_y) = \chi(\tilde{C}_y,\L_y) - \chi(\tilde{C}_y,\O_{\tilde{C}_y})\]
is constant by Riemann--Roch. Therefore, since for any point $y$ with characteristic $p$ residue field we have that $\mathrm{deg}(\L_y) \geq 0$, we have that the specialization of $\L$ to the characteristic zero point $R \subseteq \C$ has nonnegative degree as well. Therefore, $X$ is nef. 
\end{proof} 

\begin{proof}[Proof of Theorem~\ref{Campana-Peternell Implies D-Affine}]
By Corollary~\ref{Nef Tangent Bundle}, the tangent bundle on $X$ is nef. By \cite[Proposition~3.10]{DemaillyPeternellSchneiderNefTangent}, any smooth projective variety with nef tangent bundle satisfies either that $\chi(\O_X) = 0$ or $X$ is Fano. Since $X$ is $\D$-exact, we have that $H^i(X, \O_X) = 0$ if $i > 0$, and therefore $\chi(\O_X) \neq 0$ and thus our claim follows.    
\end{proof}
\section{A counterexample to the $\D$-affine conjecture in positive characteristic}\label{Char p D affine}
The goal of this section is to show that the $D$-affine conjecture is false over fields of positive characteristic. More precisely, we will show that over an algebraically closed field of characteristic $p=2$ there exists a smooth $D$-affine surface $X$ of general type. In particular, its tangent bundle $T_X$ is not nef and $X$ is not a partial flag variety. We remark that Langer \cite[Theorem 6.1]{LangerDAffine} that over an algebraically closed field of characteristic $p\geq 11$ a $D$-affine surface is either $\mathbb{P}^2$ or $\mathbb{P}^{1}\times\mathbb{P}^1$. The results of this section were obtained by GPT Astra 6.3.

\subsection{A criterion for $D$-affinity}
In this subsection, we assume that $X$ is a smooth projective variety over an algebraically closed field of characteristic $p>0$. We denote by $F:X\to X$ the absolute Frobenius morphism. We write $\mathcal{D}_{X}$ for the sheaf of differential operators in the sense of Grothendieck.

\begin{Proposition}\label{Proposition:D-affine-criterion}
Let $f:X\to\mathbb{P}^{n}$ be a finite, surjective, radical (cf. \cite[\href{https://stacks.math.columbia.edu/tag/01S2}{Tag 01S2}]{stacks-project}) morphism. The following conditions are equivalent:
\begin{enumerate}
    \item $X$ is $D$-affine,

    \item $H^{i}(X,\mathcal{O}_{X})=0$ for all $i>0$.
\end{enumerate}
\end{Proposition}

We will need the following lemma.

\begin{Lemma}\label{lemma:D-quasi-affine}
Let $f:X\to Y$ be a finite, surjective, radical morphism of smooth projective varieties. $f^{*}:\mathcal{D}_{Y}\textnormal{-mod}\to\mathcal{D}_{X}\textnormal{-mod}$ is an equivalence of categories. Moreover, $X$ is $D$-quasi-affine if and only if $Y$ is $D$-quasi-affine.
\end{Lemma}

\begin{proof}
Recall from \cite[Theorem 2.1]{Berthelot2010ANO} that the Frobenius pullback $F^{*}:\mathcal{D}_{X}\textnormal{-mod}\to \mathcal{D}_{X}\textnormal{-mod}$ (resp. $\mathcal{D}_{Y}\textnormal{-mod}\to \mathcal{D}_{Y}\textnormal{-mod}$) (and thus its $r^{\text{th}}$-power for any positive integer $r$) is an auto-equivalence of categories. Since $f$ is a finite radical morphism, we can find $r\geq 1$ and $g:Y\to X$ such that $fg=F^{r}:Y\to Y$ and $gf=F^{r}:X\to X$ (cf. \cite[Proposition 6.6]{Kollar}) and it follows that $g^{*}:\mathcal{D}_{X}\textnormal{-mod}\to\mathcal{D}_{Y}\textnormal{-mod}$ and $f^{*}:\mathcal{D}_{Y}\textnormal{-mod}\to\mathcal{D}_{X}\textnormal{-mod}$ are equivalences of categories. Moreover, $X$ is $D$-quasi-affine if and only if every $\mathcal{D}_{X}$-module has a non-zero global section, and this property is preserved by pullbacks.
\end{proof}

\begin{proof}[Proof of Proposition \ref{Proposition:D-affine-criterion}]
It is always true that (1)$\implies$(2). Moreover, $\mathbb{P}^{n}$ is $D$-affine by Haastert's theorem \cite[Satz 3.1]{Haastert} so $X$ is $D$-quasi-affine by Lemma \ref{lemma:D-quasi-affine}. It follows from \cite[Lemma 1.5]{LangerDAffine} that to finish the proof of Proposition \ref{Proposition:D-affine-criterion} we only have to show that $H^{i}(X,\mathcal{D}_{X})=0$ for $i>0$. Recall that $\mathcal{D}_{X}$ carries the so-called \textit{$p$-filtration} (cf. \cite[Section 1.2]{Haastert})
\[
\mathcal{D}_{X}=\bigcup_{e\geq 0}\mathcal{D}_{X}^{(e)},\quad \mathcal{D}_{X}^{(e)}=\mathcal{E}nd_{O_{X}^{p^{e}}}(\mathcal{O}).
\]
Moreover, we have $F_{*}^{e}\mathcal{E}nd_{O_{X}^{p^{e}}}(\mathcal{O})\simeq \mathcal{E}nd_{\mathcal{O}_{X}}(F_{*}^{e}\mathcal{O}_{X})$
which allows us to write (in the category of sheaves of abelian groups) $\mathcal{D}_{X}\simeq \varinjlim \mathcal{E}nd_{\mathcal{O}_{X}}(F_{*}^{e}\mathcal{O}_{X})$. Since $X$ is smooth, the Frobenius is flat by Kunz's theorem, see for example \cite[Lemma 51.17.6]{StacksProject}; it is also finite. Therefore, since cohomology commutes with filtered colimits, we obtain (in the category of abelian groups)
\begin{equation}\label{equation:Ext_colim}
H^{i}(X,\mathcal{D}_{X})=\varinjlim \textnormal{Ext}^{i}_{\mathcal{O}_{X}}(F_{*}^{e}\mathcal{O}_{X},F_{*}^{e}\mathcal{O}_{X})
\end{equation}
where in the Yoneda's Ext description the transition maps are given by applying the exact (since $F$ is affine) functor $F_{*}$. As in the proof of Lemma \ref{lemma:D-quasi-affine}, there exists some positive integer $r$ and some map $g: \mathbb{P}^n \to X$ such that $F^{r}=gf$, so the transition maps in (\ref{equation:Ext_colim}) factor as
\[
\textnormal{Ext}^{i}_{\mathcal{O}_{X}}(F_{*}^{e}\mathcal{O}_{X},F_{*}^{e}\mathcal{O}_{X})\xrightarrow{f_{*}}\textnormal{Ext}^{i}_{\mathcal{O}_{\P^n}}(f_{*}F_{*}^{e}\mathcal{O}_{X},f_{*}F_{*}^{e}\mathcal{O}_{X})\xrightarrow{g_{*}}\textnormal{Ext}^{i}_{\mathcal{O}_{X}}(F_{*}^{e+r}\mathcal{O}_{X},F_{*}^{e+r}\mathcal{O}_{X}).
\]
To finish the proof, it suffices to show that for $e$ large enough 
\begin{equation}\label{equation:cohomology}
\textnormal{Ext}^{i}_{\mathcal{O}_{\P^n}}(f_{*}F_{*}^{e}\mathcal{O}_{X},f_{*}F_{*}^{e}\mathcal{O}_{X})=0.
\end{equation}
Since the Frobenius morphism commutes with arbitrary morphisms, we have $f_{*}F_{*}^{e}\mathcal{O}_{X}\simeq F_{*}^{e}f_{*}\mathcal{O}_{X}$, where on the right hand side $F$ stands for the absolute Frobenius on $\mathbb{P}^{n}$. Since $f$ is finite and surjective, it is flat by miracle flatness and therefore $\mathcal{E}=f_{*}\mathcal{O}_{X}$ is a vector bundle which (by assumption) has no higher cohomology. It follows from \cite[Theorem 1.1]{Raczka} that for $e$ large enough
\[
f_{*}F_{*}^{e}\mathcal{O}_{X}\simeq F_{*}^{e}f_{*}\mathcal{O}_{X}\simeq\bigoplus_{j=0}^{n}\mathcal{O}_{\mathbb{P}^{n}}(-j)^{\oplus b_{j,e}},
\]
and therefore (\ref{equation:cohomology}) follows from the well known cohomological properties of line bundles on projective spaces, see for example \cite[Theorem 18.1.2]{VakilRisingSeaFoundationsofAlgebraicGeometry}.
\end{proof}

\subsection{The counterexample}
Now, assume that $\textnormal{char }K=2$. In \cite[Proposition I.2.14 and Remark (i)]{Ekedahl1988} Ekedahl constructed a finite radical morphism $f:X\to \mathbb{P}^{2}$, where $X$ is a surface of general type over $K$ with $H^1(X,\mathcal{O}_{X})=0$ and $\chi(X,\mathcal{O}_{X})=1$ (hence $H^{2}(X,\mathcal{O}_{X})=0$ as well). Moreover, since $f$ is finite and both the source and the target have the same dimension, $f$ is surjective. Therefore, we can apply Proposition \ref{Proposition:D-affine-criterion} to conclude that $X$ is $D$-affine. Since $X$ is of general type, $T_{X}$ is not nef. Moreover, it is well known that the automorphism group scheme of a surface of general type is finite, so $X$ is as far from a homogeneous variety as possible.

\printbibliography
\end{document}